\documentclass[a4paper,UKenglish,cleveref, autoref, thm-restate, numberwithinsect]{lipics-v2021}

\pdfoutput=1 %uncomment to ensure pdflatex processing (mandatatory e.g. to submit to arXiv)
\hideLIPIcs  %uncomment to remove references to LIPIcs series (logo, DOI, ...), e.g. when preparing a pre-final version to be uploaded to arXiv or another public repository

\title{Branch-depth is a Minor Closure of Contraction-Deletion-Depth for all Matroids}

\author{Jakub Balabán}{Faculty of Informatics, Masaryk University, Brno, Czech Republic}{jakbal@mail.muni.cz}{https://orcid.org/0000-0002-2475-8938}{Brno Ph.D. Talent Scholarship Holder – Funded by the Brno City Municipality}

\author{Petr Hlin{\v{e}}n{\'{y}}}{Faculty of Informatics, Masaryk University, Brno, Czech Republic}{hlineny@fi.muni.cz}{https://orcid.org/0000-0003-2125-1514}{}

\author{Jan Jedelský}{Faculty of Informatics, Masaryk University, Brno, Czech Republic}{xjedelsk@fi.muni.cz}{https://orcid.org/0000-0001-9585-2553}{}

\author{Kristýna Pekárková}{Faculty of Mathematics and Physics, Charles University, Prague, Czech Republic}{kristyna.pekarkova@gmail.com}{https://orcid.org/0000-0003-3539-6431}{}

\authorrunning{J. Balabán and P. Hlin{\v{e}}n{\'{y}} and J. Jedelský and K. Pekárková} %TODO mandatory. First: Use abbreviated first/middle names. Second (only in severe cases): Use first author plus 'et al.'

\Copyright{Jakub Balabán and Petr Hlin{\v{e}}n{\'{y}} and Jan Jedelský and Kristýna Pekárková} %TODO mandatory, please use full first names. LIPIcs license is "CC-BY";  http://creativecommons.org/licenses/by/3.0/

\let\subjclassHeading\relax\ccsdesc{\relax}

\keywords{Matroid, depth parameter, branch-depth, tree-depth} %TODO mandatory; please add comma-separated list of keywords

\category{} %optional, e.g. invited paper

\relatedversion{} %optional, e.g. full version hosted on arXiv, HAL, or other respository/website

\funding{The authors have been supported by the project 24-11098S of the Czech
Science Foundation.}%optional, to capture a funding statement, which applies to all authors. Please enter author specific funding statements as fifth argument of the \author macro.

\EventEditors{John Q. Open and Joan R. Access}
\EventNoEds{2}
\EventLongTitle{42nd Conference on Very Important Topics (CVIT 2016)}
\EventShortTitle{CVIT 2016}
\EventAcronym{CVIT}
\EventYear{2016}
\EventDate{December 24--27, 2016}
\EventLocation{Little Whinging, United Kingdom}
\EventLogo{}
\SeriesVolume{42}
\ArticleNo{23}
\nolinenumbers

\usepackage[utf8]{inputenc}
\usepackage[T1]{fontenc}
\usepackage{amsmath}
\usepackage{amssymb}
\usepackage{amsthm}
\usepackage{stmaryrd}
\usepackage{mathrsfs} 
\usepackage{mathtools}
\usepackage{thm-restate}

\usepackage{url}
\usepackage{todonotes}
\usepackage{mathrsfs} 
\usepackage{soul}
\usepackage{relsize}
\usepackage[all,defaultlines=3]{nowidow}
\usepackage[mathlines]{lineno}
\usepackage{multicol}
\usepackage{xspace}
\usepackage{lineno}
\usepackage{nicefrac}
\usepackage{wasysym}
\usepackage{textpos}

\usetikzlibrary{calc}

\DeclareMathOperator{\cl}{cl}

\DeclareMathOperator{\bd}{bd}

\DeclareMathOperator{\cdd}{cdd}
\DeclareMathOperator{\mcdd}{m-cdd}

\DeclareMathOperator{\csdsd}{c^{*}\hspace{-2pt}d^{*}\hspace{-3pt}d}

\DeclareMathOperator{\cpdpd}{c^{+}\hspace{-2pt}d^{+}\hspace{-3pt}d}

\DeclareMathOperator{\rnk}{r}
\DeclareMathOperator{\clo}{cl}

\newcommand{\contract}{\mathbin{\!/\!}}

\newcommand{\ca}{\mathcal}

\usepackage{todonotes}
\usepackage{tikz-cd}

\begin{document}

\maketitle

\begin{abstract}
	The notion of branch-depth for matroids was introduced by DeVos, Kwon and Oum in the last decade as a natural matroid analogue of the tree-depth of graphs.
	The contraction-deletion-depth (here abbreviated as cd-depth) is another tree-depth like parameter of matroids,
	introduced already over 30 years ago by Ding, Oporowski and Oxley under the name ``type''.
	It is easy to see that branch-depth is bounded from above by a function of cd-depth, but the converse direction fails in general.
	Recently, Bria\'nski, Kr{\'a}\v{l} and Pek\'arkov\'a [arXiv:2402.16215] proved that branch-depth is functionally equivalent
	to the minor closure of cd-depth for representable matroids.
	We prove the same result for all matroids, using a new matroid depth parameter c$^+\!$d$^+\!$-depth as an intermediate concept.
\end{abstract}

\section{Introduction}

We prove the result advertised in the paper title.
Let $\bd(M)$ denote the branch-depth and $\mcdd(M)$ the minor closure of the contraction-deletion-depth of a matroid~$M$.
(See \Cref{sec:technical} for the definitions and details.)

\begin{theorem}\label{thm:main}
For every (nonempty and finite) matroid $M$,
$$\bd(M)\leq\mcdd(M)\leq \tfrac32\cdot 3^{4\bd(M)^2} \approx \exp\big({\cal O}(\bd(M)^2)\big).$$
\end{theorem}

\section{The technical statement}\label{sec:technical}

We assume the standard terminology of matroid theory, see Oxley~\cite{Oxley}.

We say (see, e.g., \cite{DING199521,DeVKO20}) that a matroid $M'$ is \emph{c-transformed} (\emph{d-transformed}) from a matroid $M$ if
$M'$ is obtained by contracting an element of $M$, that is, $M'=M\contract e$ (deleting an element of $M$, that is, $M'=M\setminus e$, respectively)
for some~$e\in E(M)$ where $E(M)\not=\{e\}$, and $M'$ is \emph{cd-transformed} from $M$ if $M'$ is c-transformed or d-transformed from~$M$.
Observe that a c-transformation is the dual operation to a d-transformation (of the same element).

We also introduce the following far-reaching generalization of the previous concept.
\begin{definition}\label{def:plustransformation}
A pair of matroids $(M_1,M_2)$ is called a \emph{c$^+$-transformation of thickness~$\ell$} of a matroid $M$ 
if there exists a bipartition $(A,B)$ of the ground set $E(M)$, where $A\not=\emptyset\not=B$, such that $M_1=M\contract A$, $M_2=M\contract B$ and $\ell=\lambda_M(A)$.
Analogously, a pair $(M_1,M_2)$ is called a \emph{d$^+$-transformation of thickness~$\ell$} of $M$
if there exists a bipartition $(A,B)$ of the ground set $E(M)$, where $A\not=\emptyset\not=B$, such that $M_1=M\setminus A$, $M_2=M\setminus B$ and $\ell=\lambda_M(A)$.

A pair of matroids $(M_1,M_2)$ is called a \emph{c$^+\!$d$^+$-transformation of thickness~$\ell$} of~$M$
if $(M_1,M_2)$ is a c$^+$-transformation or a d$^+$-transformation of thickness~$\ell$ of~$M$.
\end{definition}
Again, a d$^+$-transformation is the dual operation to a c$^+$-transformation.

One can easily observe the following facts which will be helpful in understanding the coming definitions.
\begin{observation}\label{obs:cplusdplus}
\begin{enumerate}[a)]%
\item A matroid $M$ is the direct sum of two (nonempty) matroids $M_1$ and~$M_2$, 
if and only if $(M_1,M_2)$ is a c$^+$-transformation of~$M$ of thickness~$0$, if and only if $(M_1,M_2)$ is a d$^+$-transformation of~$M$ of thickness~$0$.
\item A matroid $M_1$ is a c-transformation (resp., d-transformation) of a matroid $M$, if and only if a pair $(M_1,M_2)$,
where $M_2$ is a single-element matroid, is a c$^+$-transformation (resp., d$^+$-transformation) of~$M$ of thickness at most~$1$.
\end{enumerate}
\end{observation}

The two measures of interest, cd-depth and c$^+\!$d$^+\!$-depth, are defined recursively.

\begin{definition}[cd-depth, \cite{DING199521,DeVKO20}]\label{def:cdd}
The \emph{cd-depth} of a matroid $M$, denoted by $\cdd(M)$, is defined by the following recursion
$$\cdd(M)=\begin{cases}
	1 & \mbox{if $M$ has at most one element,}\\
	\max\{\cdd(M_i): \mbox{$M_i$ is a component of~$M$}\} & \mbox{if $M$ is disconnected,}\\
	\min\{1+\cdd(M'): \mbox{$M'$ is cd-transformed from~$M$}\}\hspace*{-4em} & \hspace*{5em}\mbox{otherwise.}
\end{cases}$$
\end{definition}

\begin{definition}[c$^+\!$d$^+\!$-depth]\label{def:cpdpd}
The \emph{c$^+\!$d$^+\!$-depth} of a matroid $M$, denoted by $\cpdpd(M)$, is defined by the following recursion
$$\cpdpd(M)=\begin{cases}
	1 & \mbox{if $M$ has at most one element,}\\
	\min\{\ell+\max\{\cpdpd(M_1),\,\cpdpd(M_2)\}: \mbox{$(M_1,M_2)$ is }\hspace*{-4em}\\
	 \qquad\mbox{a c$^+\!$d$^+$-transformation of thickness~$\ell$ of~$M$}\}\hspace*{-12em} & \hspace*{5em}\mbox{otherwise.}
\end{cases}$$
\end{definition}

From \Cref{obs:cplusdplus}\,a) and \Cref{def:cpdpd} we obtain:
\begin{observation}\label{obs:maxoncomps}
If a matroid $M$ is a direct sum of matroids $M_1$ and $M_2$, then $\cpdpd(M)=\max\{\cpdpd(M_1),\cpdpd(M_2)\}$.
\end{observation}

By \Cref{obs:cplusdplus}\,b) and induction, we easily get:
\begin{observation}\label{obs:cpdpdsmaller}
For every matroid $M$, $\cpdpd(M)\leq\cdd(M)$.
\end{observation}

The following is an easy consequence of \Cref{def:plustransformation} and \Cref{def:cpdpd}:
\begin{observation}\label{obs:cpdpminor}
If $M^*$ is the dual of a matroid $M$, then~$\cpdpd(M^*)=\cpdpd(M)$.
\end{observation}

Since it is easy to construct, as in \cite{DBLP:journals/corr/abs-2604-04896}, examples of matroids $M$ and their minors $M_1$
such that $\cdd(M_1)$ is arbitrarily larger than~$\cdd(M)$, it makes good sense to also define:

\begin{definition}[minor-cd-depth, \cite{DBLP:journals/corr/abs-2402-16215old}]
The \emph{minor-cd-depth} of a matroid $M$, denoted by $\mcdd(M)$, is the minor closure of ordinary cd-depth, that is
$$\mcdd(M)=\min\{\cdd(N): \mbox{$M$ is a minor of~$N$}\}.$$
\end{definition}

\medskip
Furthermore, the branch-depth measure $\bd(M)$ of a matroid $M$ has been defined by DeVos, Kwon, and Oum~\cite{DeVKO20}.
In a nutshell, a \emph{branch-depth decomposition} of a matroid $M$ is a tree $T$ associated with a bijection from the elements $E(M)$ of $M$ to the leaves of $T$.
The width of an internal node $w$ of $T$ is the maximum connectivity of a set $X\subseteq E(M)$ where $X$ is the union of the elements
mapped to the leaves in a union of components of~$T-w$.
The \emph{branch-depth} of $M$ is then the minimum $k$ such that there exists a branch-depth decomposition of $M$ of both radius and maximum width over its nodes at most~$k$.

\medskip
Our core technical result is the following one:

\begin{theorem}\label{thm:maintech0}
For every (nonempty and finite) matroid $M$,
$$\mcdd(M)\leq \frac12\left(3^{\cpdpd(M)}-1\right).$$
That is, there is a matroid $N$ such that $M$ is a minor of $N$ and $\cdd(N)\leq \tfrac12\big(3^{\cpdpd(M)}-1\big)$.
\end{theorem}

\Cref{thm:maintech0} will be proved in the main part of the paper below.

We now relate the new findings to matroid branch-depth.
A measure closely related to c$^+\!$d$^+\!$-depth is c$^*$d$^*$-depth \cite{DBLP:journals/corr/abs-2604-04896}.
Balab{\'{a}}n, Hlin\v{e}n{\'{y}}, Jedelsk{\'{y}} and Pek{\'{a}}rkov{\'{a}} show [unpublished] a straightforward relation:
\begin{proposition}[BHJP]\label{pro:cpdpdcsdsd}
For every matroid $M$, $\>\csdsd(M)\leq\cpdpd(M)\leq2\csdsd(M)-1$.
\end{proposition}

Furthermore, Bria\'nski, Hlin\v{e}n\'y, Kr{\'{a}}l', and Pek{\'{a}}rkov{\'{a}}~\cite{DBLP:journals/corr/abs-2402-16215prep} prove the following inequality:
\begin{theorem}[BHKP~\cite{DBLP:journals/corr/abs-2402-16215prep}]\label{thm:bdboundstar}
For every matroid $M$, the c$^*\!$d$^*$-depth of $M$ is related to the branch-depth of $M$ as follows: $\bd(M)\leq\csdsd(M)\leq2\bd(M)^2+1$.
\end{theorem}

By \Cref{thm:bdboundstar} together with \Cref{pro:cpdpdcsdsd}, we immediately get:
\begin{corollary}\label{thm:bdboundplus}
For every matroid $M$, $\>\bd(M)\leq\cpdpd(M)\leq4\bd(M)^2+1$.
\end{corollary}
We remark that the precise lemmas and supporting arguments leading to the proof of \Cref{thm:bdboundstar} in~\cite{DBLP:journals/corr/abs-2402-16215prep} 
actually give the same stronger upper bound as in \Cref{thm:bdboundstar} also for $\cpdpd(M)$, but this is a negligible improvement.

\Cref{thm:maintech0} together with \Cref{thm:bdboundplus}, \Cref{obs:cpdpdsmaller} and minor-monotonicity of branch-depth immediately imply \Cref{thm:main}.

\section{Mixed cd-decompositions}\label{sec:mixed}

Our first task in a quest to prove \Cref{thm:maintech0} is to define a suitable type of a tree-like decomposition 
of a matroid which will ``interpolate'' between \Cref{def:cdd} and \Cref{def:cpdpd}.

\begin{definition}[Mixed cd-decomposition]\label{def:mixedcd}
Let $M$ be a matroid and $\ca N$ denote the set of minors of~$M$.
Let $T$ be a rooted tree, with the set of leaves $L\subseteq V(T)$, coupled with mappings $\mu:V(T)\to\ca N$, 
$\nu:(V(T)-L)\to\{\mbox{`$\,\contract\,$'},\mbox{`$\,\setminus\!$'}\}$ and $\tau:(V(T)-L)\to E(M)$.
Then $(T,\mu,\nu,\tau)$ is a \emph{mixed cd-decomposition} of $M$ if all following are satisfied:
\begin{enumerate}[a)]
\item If $r\in V(T)$ is the root of~$T$, then~$\mu(r)=M$.
\item If $t\in V(T)$ is not a leaf and $N_1=\mu(t)$, we have $\tau(t)\in E(N_1)$, and define the matroid $\overline{\mu}(t)$ as follows:
$\overline{\mu}(t)=N_1\contract\tau(t)$ if $\nu(t)=\mbox{`$\,\contract\,$'}$, and $\overline{\mu}(t)=N_1\setminus\tau(t)$ if $\nu(t)=\mbox{`$\,\setminus\!$'}$.
Let $t_1,\ldots,t_a$ for $a\geq1$ be the children of $t$ in~$T$.
Then $\overline{\mu}(t)$ is the direct sum of the matroids $\mu(t_1),\ldots,\mu(t_a)$.
\end{enumerate}
Let $f(n)=\tfrac32\cdot3^n-\tfrac12$. 
Then $(T,\mu,\nu,\tau)$ is a {mixed cd-decomposition} of $M$ \emph{of depth $d$} if:
\begin{enumerate}[c)]
\item  If $t_0\in L$ is a leaf of $T$, let $M_0=\mu(t_0)$ and $d_0=\cpdpd(M_0)$.
Then $d_0\leq d$ and the number of vertices on the path from $t_0$ to the root of $T$ is at most $f(d-d_0)$.
\end{enumerate}
We will abbreviate a decomposition $(T,\mu,\nu,\tau)$ as $T$ if the mappings are implicitly clear.
\end{definition}

\begin{observation}\label{obs:mixedduality}
If $(T,\mu,\nu,\tau)$ is a mixed cd-decomposition of a matroid $M$, then $(T,\mu',\nu',\tau)$ is a mixed cd-decomposition of the dual matroid $M^*$,
where $\mu'(t)=\mu(t)^*$ (the~dual matroid of~$\mu(t)$) and $\nu'(t)=\mbox{`$\contract\,$'}$ $\iff$ $\nu(t)=\mbox{`$\,\setminus\!$'}$ holds for all~$t\in V(T)$.
\end{observation}

\begin{observation}\label{obs:mixedbasic}
a) A single-node tree $T=\{t\}$ such that $\mu(t)=M$ is a mixed cd-decomposition of a matroid $M$ of depth~$\cpdpd(M)$.

b) If there exists a mixed cd-decomposition $(T,\mu,\nu,\tau)$ of depth~$d$ of a matroid $M$, such that $|E(\mu(t))|\leq1$ holds
for every leaf $t\in V(T)$, then~$\cdd(M)\leq f(d-1)$.
\end{observation}

\begin{lemma}\label{obs:mixedcomponents}
If a connected matroid $M$ has a mixed cd-decomposition $(T,\mu,\nu,\tau)$ of depth~$d$, then $M$ also has a mixed cd-decomposition $(T',\mu',\nu',\tau')$ of depth $d$
such that for every $t\in V(T')$, the matroid $\mu'(t)$ is connected.

Furthermore, the number of leaves of $T'$ is not smaller than that of $T$, and the union of the ground sets of the leaf matroids in
$(T',\mu',\nu',\tau')$ stays the same as in $(T,\mu,\nu,\tau)$.
\end{lemma}
\begin{proof}
Pick a mixed cd-decomposition $(T',\mu',\nu',\tau')$ of depth $d$ which minimizes the number of nodes $t\in V(T')$ such that $\mu'(t)$ is disconnected.
Assume that for some non-root node $t\in V(T')$ we have $\mu'(t)$ disconnected, and $\mu'(t')$ is already connected for all descendants $t'$ of $t$.
Let the connected components of $\mu'(t)$ be $M_1,\ldots,M_a$ for $a\geq2$.
We form a new decomposition $T''$ by expanding $t$ into $a$ new nodes $t_1,\ldots,t_a$, where each $t_i$, $1\leq i\leq a$, inherits
the rooted subtree of $t$ from $T'$ restricted to the descendant nodes $t'$ such that $\tau(t')\in E(M_i)$.
The maps $\mu',\nu',\tau'$ are naturally adjusted to this change. The depth does not increase thanks to \Cref{obs:maxoncomps}.
Then $T''$ contradicts our minimizing choice of~$T'$, and the claim follows.
\end{proof}

The general idea behind our proof of \Cref{thm:maintech0} is to start from the decomposition of \Cref{obs:mixedbasic}\,a),
and iteratively ``refine'' this decomposition (with enlarging~$M$) until we reach the decomposition shape as in \Cref{obs:mixedbasic}\,b) 
without increasing the mixed depth.
To reach our goal, we need a few technical terms and lemmas.

For a mixed cd-decomposition $T=(T,\mu,\nu,\tau)$ of a matroid $M$ and a node $t\in V(T)$, 
we denote by $Q_t\subseteq T$ the path from $t$ to the root of~$T$.
We call a set $C\subseteq E(M)$ the \emph{contract set} of $t$ in the decomposition $T$ if $C$ is the set of the elements $\tau(s)$ 
over the nodes $s$ of $Q_t-t$ such that $\nu(s)=\mbox{`$\contract\,$'}$, i.e., $C=\{\tau(s): s\in V(Q_t)\setminus\{t\}\wedge \nu(s)=\mbox{`$\contract\,$'}\}$.
Analogously, we call the \emph{delete set} of $t$ in $T$ the set $D=\{\tau(s): s\in V(Q_t)\setminus\{t\}\wedge \nu(s)=\mbox{`$\setminus$'}\}$.

\begin{observation}\label{obs:delecontrset}
If $(T,\mu,\nu,\tau)$ is a mixed cd-decomposition of a matroid $M$, $\>t\in V(T)$ and $C$ and $D$ are in order the contract and delete sets of $t$ in~$T$,
then the matroid~$M\contract C\setminus D$ is a direct sum of the matroid $\mu(t)$ and another matroid.
(In other words, $\mu(t)$ is a collection of components of~$M\contract C\setminus D$.)

Consequently, if $M'$ denotes the restriction of $M$ to $E(\mu(t))\cup C\cup D$, then $\mu(t)=M'\contract C\setminus D$.
\end{observation}

Let $M$ and $M_0$ be matroids such that $M_0=M\setminus Y$ for $Y\subseteq E(M)$, and $(A,B)$ be a bipartition of~$E(M_0)$.
If $Y\subseteq\cl_M(A)\cap\cl_M(B)$ and $\rnk_M(Y)=\lambda_{M_0}(A)$, then the matroid $M$ is called a \emph{filled extension}
of the matroid $M_0$ by $Y$ in $(A,B)$.

\begin{observation}\label{obs:contriguts}
If a matroid $M$ is a filled extension of a matroid $M_0$ by $Y$ in a bipartition $(A,B)$ of~$E(M_0)$,
then the matroid $M\contract Y$ is the direct sum of the matroids $M_0\contract A$ and $M_0\contract B$.
\end{observation}

A pair $(X,Y)$ of disjoint sets $X,Y\subseteq E(M)$ is a \emph{bispan} if $E(M)=\cl_M(X)\cup\cl_M(Y)$.
Note that any bipartition of $E(M)$ is a bispan, but the converse is not necessarily true.
A bispan $(X,Y)$ is a \emph{connected bispan} if $\rnk_M(X)+\rnk_M(Y)>\rnk(M)$.
An extension $M^+$ of $M$ by $e$ is called \emph{relatively free in a bispan $(X,Y)$} of $M$ if $e\in\cl_{M^+}(Z)$ for $Z\subseteq E(M)$,
if and only if $(X\cup Z,Y\cup Z)$ is a modular pair in~$M$.
One can dually define a \emph{relatively free coextension in a bispan $(X,Y)$} of~$M$.
Some core facts related to relatively free extensions follow.

\begin{theorem}[Geelen, Gerards, and Whittle~{\cite[Theorem 6.1 and Claim 6.3.1]{DBLP:journals/siamdm/GeelenGW06}}]
\label{thm:GGWadde}
Let $M$ be a matroid and let $(A,B)$ be a connected bispan in $M$. % such that $\lambda_M(A,B)>0$.
Then there exists a matroid $N$ on the ground set $E(M)\cup\{e\}$ which is a relatively free extension of $M$ by $e$ in $(A,B)$.
In particular, $e$ is not a loop and $e\in\clo_{N}(A)\cap\clo_{N}(B)$.
\end{theorem}

\Cref{thm:GGWadde} can be used to construct and use filled extensions in bipartitions in arbitrary matroids (which is in general a very nontrivial task).
\begin{corollary}\label{cor:GGWadde}
Let $M_0$ be a matroid and $(A,B)$ a bipartition of $E(M_0)$ such that $\lambda_{M_0}(A)=\ell>0$.
For $i=1,\ldots,m$ where $m\geq\ell$, let a matroid $M_i$ be obtained from $M_{i-1}$ as a relatively free extension of $M_{i-1}$ 
by a new element $e_i$ in $(A,B)$ (\Cref{thm:GGWadde}).
Then the resulting matroid $M_m$ is a filled extension of $M_0$ by $Y=\{e_1,\ldots,e_m\}$.
Consequently (\Cref{obs:contriguts}), the matroid $M_m\contract Y$ is the direct sum of the matroids $M_0\contract A$ and $M_0\contract B$.
\end{corollary}
\begin{proof}
It suffices to prove that $Y$ contains no circuits of size at most~$\ell$.
This is proved for $Y_i=\{e_1,\ldots,e_i\}$ by induction on~$i$, where the base case of $i=1$ is proved by \Cref{thm:GGWadde}.
Assume now $i\geq1$ and, for a contradiction, that there is a circuit $C$ in $M_{i+1}$ such that~$|C|\leq\ell$ and $e_{i+1}\in C\subseteq Y_{i+1}$.
Let $C'=C-\{e_{i+1}\}$. By definition, $(A\cup C',B\cup C')$ is a modular pair in~$M_{i}$. So,
\begin{align*}
\rnk_{M_i}(C')=\rnk_{M_i}(A\cup C')+\rnk_{M_i}(B\cup C')-\rnk(M_i)=\rnk_{M_0}(A)+\rnk_{M_0}(B)-\rnk(M_0)=\ell>|C'|
,\end{align*}
which is absurd.
\end{proof}

Note that if $A$ is a separator in $M_0$ ($\ell=0$ in \Cref{cor:GGWadde}), then a filled extension is simply~$M_m=M_0$ 
(possibly with $Y$ consisting of loops if $m>\ell$). 
So, the conclusion of \Cref{cor:GGWadde} is well founded also in such case of~$\ell=0$.

\subparagraph*{Proof outline.}
With the stated tools, we can summarize our proof strategy towards \Cref{thm:maintech0}.
\begin{enumerate}[(I)]
\item\label{it:starti} Let $d=\cpdpd(M)$. 
We pick a mixed cd-decomposition $(T,\mu,\nu,\tau)$ of some major $N$ of~$M$ which is of depth~$d$, 
for every node $t\in V(T)$ the matroid $\mu(t)$ is connected, for every leaf $t\in V(T)$ it is $\emptyset\not=E(\mu(t))\subseteq E(M)$, 
and the number of leaves of $T$ is maximized.
Such a decomposition exists by \Cref{obs:mixedbasic}\,a) and \Cref{obs:mixedcomponents}.
\item\label{it:startii}
If $|E(\mu(t))|\leq1$ for every leaf $t\in V(T)$, then \Cref{thm:maintech0} follows by \Cref{obs:mixedbasic}\,b).
So, we may further assume that for some leaf $t_0\in V(T)$, the matroid $M_0=\mu(t_0)$ has more than one element and $d_0=\cpdpd(M_0)>1$.
\item\label{it:breaki}
By \Cref{def:cpdpd}, there exists a pair of matroids $(M_1,M_2)$ which is a c$^+$d$^+$-transfor\-mation of~$M_0$ of thickness~$0<\ell<d_0$.
Up to duality (\Cref{obs:mixedduality}), we assume that $(M_1,M_2)$ is a c$^+$-transformation of~$M_0$ by a bipartition~$(A,B)$.
By \Cref{cor:GGWadde} there is a matroid $N_0$ being a filled extension of $M_0$, such that the contraction $N_0\,\contract\,(E(N_0)-E(M_0))$ 
is a direct sum of $M_1$~and~$M_2$.
Moreover, $\cpdpd(M_1),\,\cpdpd(M_2)\leq d_0-\ell$.
\item\label{it:corestep}
The core step is to construct, using \Cref{cor:GGWadde}, a suitable filled extension $N^+$ of a modification of the matroid $N$,
together with an adjusted mixed cd-decomposition $(T,\mu',\nu,\tau)$ satisfying the following~properties (see further \Cref{lem:N+expansion}).
Denoting by $r\in V(T)$ the root of $T$ and by $S_{t_0}$ the path from $t_0$ to $r$ in~$T$, these are
\begin{itemize}
\item in the root, $\mu'(r)=N^+$, and $\mu'(t)=\mu(t)$ for all nodes $t\in V(T)-V(S_{t_0})$,
\item the matroids $\mu'(t)$ are accordingly adjusted for all $t\in V(S_{t_0})$, 
and the resulting matroid $N_1=\mu'(t_0)$ contains both $N_0$ from Step~\eqref{it:breaki} and the direct sum of $M_1$~and~$M_2$ as minors, and
\item $|E(N_1)|-|E(M_0)|+f(d-d_0) \leq f(d-(d_0-\ell))$.
\end{itemize}
These properties, when satisfied, allow to make a new mixed cd-decomposition $T_1$ from $T$ by adding a subtree of $t_0$ decomposing the matroid $N_1$ 
into the direct sum of $M_1$ and $M_2$, and still keeping overall depth of the mixed cd-decomposition at most~$d$.
Then $T_1$ would contradict our maximal choice of $T$, thus proving the desired conclusion.
\end{enumerate}

Note that the outlined strategy can also be thought of as a strategy recursively (top-down) constructing a major $N$ of~$M$
alongside with a ``partial cd-decomposition'' of~$N$, while maintaining a complex induction invariant expressed in \Cref{def:mixedcd}.

\section{Core proofs}\label{sec:proofs}

To conclude crucial Step~\eqref{it:corestep} of the overview from \Cref{sec:mixed}, 
we first prove several auxiliary matroid lemmas suited to our needs (specifically to \Cref{lem:N+expansion}).
The first two lemmas are crafted to, informally, ``transfer'' a filled extension between a leaf matroid $M_0$ of Step~\eqref{it:breaki}
and the root matroid of the current decomposition.

\begin{lemma}\label{lem:rfdirectsum}
Let $M$ be a matroid and $(A,B,C,D)$ a partition of $E(M)$ such that $C$ and $D$ may possibly be empty.
Moreover, assume that there is $D'\subseteq D$ such that $D-D'$ is a separator in $M\setminus D'$, i.e.~$\lambda_{M\setminus D'}(D-D')=0$,
and that $C$ is a set of coloops in $M\setminus D'$ and $D'$ is a set of coloops in $M\setminus C$.
Let $M'=M\setminus D\contract C$.

Assume that $M^+$ is a matroid which is a filled extension of $M$ by a set $Y=E(M^+)-E(M)$ in the bipartition $(A\cup C,\, B\cup D)$.
Then $M^+\setminus(C\cup D)\contract Y$ equals the direct sum of the matroids $M'\contract A$~and~$M'\contract B$.
\end{lemma}
\begin{proof}
By \Cref{obs:contriguts}, $M^+\contract Y$ equals the direct sum of the matroids $M\contract(A\cup C)$ and $M\contract(B\cup D)$.
Now, component-wise, $M\contract(A\cup C)\setminus D=(M\setminus D\contract C)\contract A=M'\contract A$
and analogously $M\contract(B\cup D)\setminus C=(M\setminus C\contract D)\contract B$.
To prove that the latter matroid equals $M'\contract B$, we only need to compare the matroids $M\setminus D\contract C$ and $M\setminus C\contract D$.

Since $D'$ is a set of coloops in $M\setminus C$, we have $M\setminus C\contract D=M\setminus(C\cup D')\contract(D-D')$,
and since $C$ is a set of coloops in $M\setminus D'$, we have $M\setminus(C\cup D')=M\setminus D'\contract C$.
Furthermore, since $D-D'$ is a separator in $M\setminus D'$, we get $(M\setminus D')\contract(D-D')=(M\setminus D')\setminus(D-D')=M\setminus D$.
To summarize,
\begin{align*}
M\setminus C\contract D &= M\setminus(C\cup D')\contract(D-D') = (M\setminus D'\contract C)\contract(D-D')
\\	&= (M\setminus D'\contract(D-D'))\contract C = M\setminus D\contract C,
\end{align*}
as desired.
\end{proof}

\begin{lemma}\label{lem:rfcontracting}
Let $M$ be a matroid, $C\subseteq E(M)$ and $M'=M\contract C$.
Let $(A,B)$ be a bipartition of $E(M)$ such that $C\subseteq B$ and $B'=B-C$.
Assume that $M^+$ is a matroid which is a filled extension of $M$ by a set $Y$ in $(A,B)$.
Then $M^+\contract C$ is a filled extension of $M'$ by $Y$ in $(A,B')$.
\end{lemma}
\begin{proof}
By definition of a filled extension, $Y\subseteq\cl_{M^+}(A)\cap\cl_{M^+}(B)$.
Then $Y\subseteq\cl_{M^+\contract C}(A)$ since $C\cap A=\emptyset$, and $Y\subseteq\cl_{M^+\contract C}(B-C)=\cl_{M^+\contract C}(B')$.
We also get the following rank identities from the definition; $\rnk_{M}(A)=\rnk_{M^+}(A\cup Y)$, so $\rnk_{M}(A\cup C)=\rnk_{M^+}(A\cup Y\cup C)$,
and~$\rnk_{M^+}(Y)=\lambda_{M}(A)=\rnk_{M}(A)+\rnk_{M}(B)-\rnk(M)$.
To show that $M^+\contract C$ is a filled extension of $M'$ by $Y$ in $(A,B')$, it remains to prove that $\rnk_{M^+\contract C}(Y)\stackrel?=\lambda_{M'}(A)$.

\smallskip
We have $\rnk_{M^+\contract C}(Y)=\rnk_{M^+}(Y\cup C)-\rnk_{M}(C)$ and, by submodularity,
\begin{align*}
\rnk_{M^+}(Y\cup C) &\geq \rnk_{M^+}(A\cup Y\cup C)-\rnk_{M^+}(A\cup Y)+\rnk_{M^+}(Y)
\\	&=\rnk_{M}(A\cup C)-\rnk_{M}(A)+\rnk_{M^+}(Y)
\\	&=\rnk_{M}(A\cup C)-\rnk_{M}(A)+\rnk_{M}(A)+\rnk_{M}(B)-\rnk(M)
\\	&=\rnk_{M}(A\cup C)+\rnk_{M}(B)-\rnk(M)
\\	&=\rnk_{M}(A\cup C)-\rnk_M(C)+\rnk_{M}(B)-\rnk_M(C)-\rnk(M)+2\rnk_M(C)
\\	&=\rnk_{M'}(A)+\rnk_{M'}(B')-\rnk(M')+\rnk_M(C) = \lambda_{M'}(A)+\rnk_M(C)
.\end{align*}
We thus conclude $\rnk_{M^+\contract C}(Y)\geq\lambda_{M'}(A)$, and since the opposite inequality follows directly
from $Y\subseteq\cl_{M^+\contract C}(A)\cap\cl_{M^+\contract C}(B')$ shown above, the proof is finished.
\end{proof}

\Cref{lem:contractincoext} will be used to prove that the modifications we perform in Step~\eqref{it:corestep} of the outline
(that is, in further \Cref{lem:N+expansion}) do not harm the current mixed cd-decomposition.

\begin{lemma}\label{lem:contractincoext}
Let $N$ be a matroid, $Y\subseteq E(N)$ and $F_1,F_2\subseteq E(N)-Y$ such that $F_1\cap F_2=\emptyset$. 
Assume that the set $F_1$ consists of coloops in the matroid $N\setminus(Y\cup F_2)$.
Let $P=N\setminus(Y\cup F_2)\contract F_1$.
Assume further that there is a component $P_0$ of the matroid $P$ such that $Y\subseteq\cl_{N}(E(P_0)\cup F_1)$.

Let $P_0,P_1,\ldots,P_a$ denote all components of~$P$.
Then the matroid $N\setminus F_2$ is a direct sum of a matroid $P'$ and the matroids $P_1,\ldots,P_a$,
where $P'$ is such that $P_0=P'\setminus Y\contract F_1$.
\end{lemma}

\begin{proof}
Denote by $N_2=N\setminus F_2$, and note that $N_2\setminus Y\contract F_1=P$.
Since $P_0$ is a component of $P$, we have $\lambda_{P}(E(P_0))=0$.
Since each element of $F_1$ in the matroid $N_2\setminus Y$ is a coloop by the assumptions,
and so $\rnk_{N_2\setminus Y}(E(P_0)\cup F_1)=\rnk_{P}(E(P_0))+|F_1|$, we can conclude that
$\lambda_{N_2\setminus Y}(E(P_0)\cup F_1)=0$ via the following simple calculus
\begin{align*}
\lambda_{N_2\setminus Y}(E(P_0)\cup F_1) &=\rnk_{N_2\setminus Y}(E(P_0)\cup F_1)+\rnk_{N_2\setminus Y}(E(P)-E(P_0))-\rnk(N_2\setminus Y)
\\	&=\big(\rnk_{P}(E(P_0))+|F_1|\big)+\rnk_{P}(E(P)-E(P_0))-\big(\rnk(P)+|F_1|\big)
\\	&=\rnk_{P}(E(P_0))+\rnk_{P}(E(P)-E(P_0))-\rnk(P) =\lambda_{P}(E(P_0))=0
.\end{align*}

Our next step is to prove $\lambda_{N_2}(E(P_0)\cup F_1\cup Y)=0$.
Since $Y\subseteq\cl_{N}(E(P_0)\cup F_1)$ by the assumptions, $\rnk_{N}(E(P_0)\cup F_1\cup Y)=\rnk_{N}(E(P_0)\cup F_1)$, and so
$\rnk_{N_2}(E(P_0)\cup F_1\cup Y)=\rnk_{N_2}(E(P_0)\cup F_1)$ since $N_2$ is a restriction of $N$ containing $E(P_0)\cup F_1\cup Y$,
and likewise $\rnk_{N_2}(E(P_0)\cup F_1)=\rnk_{N_2\setminus Y}(E(P_0)\cup F_1)$.
We thus conclude
\begin{align*}
\lambda_{N_2}(E(P_0)\cup F_1\cup Y) &=\rnk_{N_2}(E(P_0)\cup F_1\cup Y)+\rnk_{N_2}(E(P)-E(P_0))-\rnk(N_2)
\\	&=\rnk_{N_2\setminus Y}(E(P_0)\cup F_1)+\rnk_{N_2\setminus Y}(E(P)-E(P_0))-\rnk(N_2\setminus Y)
\\      &=\lambda_{N_2\setminus Y}(E(P_0)\cup F_1)=0
.\end{align*}

Therefore, we choose $P'$ as the restriction $P'=N_2\restriction(E(P_0)\cup F_1\cup Y)$; then $N_2$ is a direct sum of $P'$ and $N_2\restriction(E(P)-E(P_0))$.
Furthermore, since $N_2\setminus Y\contract F_1=P$, we get that $P'\setminus Y\contract F_1=P_0$ and the remaining components of
$N_2\restriction(E(P)-E(P_0))$ in some order coincide with the components of $P$ other than~$P_0$.
\end{proof}

As sketched above, the key step in an implementation of our proof strategy is an ability to ``propagate'' a local filled extension (or dually coextension)
from the matroid in a leaf node of our mixed cd-decomposition to the major matroid of the whole decomposition.
This is exactly the purpose of the coming two mutually correlated lemmas.

\begin{lemma}\label{lem:N+expansion}
Consider a mixed cd-decomposition $(T,\mu,\nu,\tau)$ of a matroid $N$, such that for every node $t\in V(T)$ the matroid $\mu(t)$ is connected.
Let $t_0\in V(T)$ be a leaf of $T$ such that $M_0=\mu(t_0)$ is a matroid with at least $2$ elements, and $(A,B)$ where $A\not=\emptyset\not=B$
be a bipartition of $E(M_0)$.
Let $D_2\subseteq E(N)$ be the delete set of $t_0$ in the decomposition~$T$.

Let $N^+$ be a matroid which has $N$ as a minor and is constructed as follows:
\begin{itemize}
\item Add to $N$ a set $D_1$ of the same cardinality as $D_2$, forming a matroid $N'$, 
such that each element of $D_2$ makes a series pair with one element of~$D_1$ in~$N'$ (then $N=N'\contract D_1$).
\item Apply \Cref{cor:GGWadde} to construct a matroid~$N^+$ from $N'$ by adding a set $Y$ of cardinality and rank equal to $\lambda_{N'}(A\cup D_1)$ 
as a filled extension in the bipartition $(A\cup D_1,\,E(N)-A)$ (then~$N'=N^+\setminus Y$, and so $N=N^+\setminus Y\contract D_1$).
\end{itemize}

Further, let $\mu'$ be a mapping from $V(T)$ to the set of minors of $N^+$ defined as follows:
\begin{itemize}
\item Let the nodes of the path in $T$ from the root to $t_0$ be in order $(s_1,s_2,\ldots,s_b=t_0)$ where $s_1$ is the root.
Then $\mu'(s_1)=N^+$ and $\mu'(u)=\mu(u)$ for all $u\in V(T)-\{s_1,\ldots,s_b\}$.
\item For $i=1,\ldots,b-1$ in order, let (cf.~\Cref{def:mixedcd}\,b)) $\>\overline{\mu'}(s_i)$ be defined as follows:
$\overline{\mu'}(s_i)=\mu'(s_i)\contract\tau(s_i)$ if $\nu(s_i)=\mbox{`$\,\contract\,$'}$, and 
$\overline{\mu'}(s_i)=\mu'(s_i)\setminus\tau(s_i)$ if $\nu(s_i)=\mbox{`$\,\setminus\!$'}$.
Then $\mu'(s_{i+1})$ is the restriction of $\overline{\mu'}(s_i)$ to the set $E(\mu(s_{i+1}))\cup Y\cup D_1$.
\end{itemize}

Then $(T,\mu',\nu,\tau)$ is a mixed cd-decomposition of the matroid $N^+$.
\end{lemma}

\begin{proof}
First, we observe that the matroid $N^+$ is, indeed, well defined.
The construction of $N'$ from $N$ can be done as a sequence of $|D_2|$ serial coextensions, applied to each element of~$D_2$ independently.
The construction of $N^+$ from $N'$ is also sound by \Cref{cor:GGWadde}.

We need to verify the three conditions of \Cref{def:mixedcd} in $(T,\mu',\nu,\tau)$.
Condition a) is true by our definition of~$\mu'$, and condition c) is not relevant at this point.
Condition b) is true by the definition of~$\mu'$ for all non-leaf nodes of $T$ except $s_1,\ldots,s_{b-1}$.
So, consider $i\in\{1,\ldots,b-1\}$ and the node $t=s_i$, and let $u_1=s_{i+1},u_2,\ldots,u_c$ be the children of~$t$.
Let $F_2\subseteq D_2$ be the delete set of $u_1$ in the decomposition $T$,
and $F_1\subseteq D_1$ be the elements forming series pairs with those of $F_2$ in~$N'$.
Let $C\subseteq E(N)$ be the contract set of~$u_1$ in the decomposition~$T$.
Note that $F_2$ and $C$ are intentionally chosen in a way that~$\tau(t)\in F_2\cup C$.
So, in particular, the matroid $\overline{\mu}(t)$ is a direct sum of components (including $\mu(u_1)\,$) of the matroid 
$N^+\contract C\setminus(F_2\cup Y)\contract D_1$ by \Cref{def:mixedcd} and our construction of~$N^+$.
Consequently, the component $P_0$ of the matroid $P=N^+\contract C\setminus(F_2\cup Y)\contract F_1$ containing the component $\mu(u_1)$ of $\,\overline{\mu}(t)$
satisfies that $P_0$~is obtained from $\mu(u_1)$ by a sequence of serial coextensions applied to each element of~$D_2-F_2$.

We now verify the assumptions of \Cref{lem:contractincoext} for the matroid $N^+\contract C$, the sets $Y,F_1,F_2$, and $P$ and~$P_0$.
Validity of $F_1\cap F_2=\emptyset$ and of coloops in $F_1$ are clear from our construction of the set $D_1$ in~$N'$.
Further, indeed, $P=(N^+\contract C)\setminus(F_2\cup Y)\contract F_1$ of \Cref{lem:contractincoext} is as defined here, 
and $P_0$ as defined here is a connected matroid which is a component of $P$.
Since $E(P_0)\supseteq E(\mu(u_1))\supseteq E(M_0)\supseteq A$ and $D_1-F_1\subseteq E(P_0)$, we get $A\cup D_1\subseteq E(P_0)\cup F_1$.
Then, since $Y\subseteq\cl_{N^+}(A\cup D_1)$ by our construction, we conclude $Y\subseteq\cl_{N^+}(E(P_0)\cup F_1)$ and hence $Y\subseteq\cl_{N^+\contract C}(E(P_0)\cup F_1)$.
Therefore, \Cref{lem:contractincoext} can be applied here.

Let $\ca P=\{P_0,P_1,\ldots,P_a\}$ (as in \Cref{lem:contractincoext}) denote the set of all components of~$P$.
Let $\ca P_0\subseteq\ca P$ be those components which intersect $E(\mu(t))$ (note that $\ca P$ includes also members whose ground set belongs to $E(N^+)\setminus E(\mu(t))\,$).
Then actually $\ca P_0=\{P_0,\mu(u_2),\ldots,\mu(u_c)\}$.
By \Cref{lem:contractincoext}, the matroid $N^+\contract C\setminus F_2$ is a direct sum of a matroid $P'$ and the matroids $P_1,\ldots,P_a$,
where $P'$ is such that $P_0=P'\setminus Y\contract F_1$.
Observe that $P'=\mu'(u_1)$ and $\mu(u_j)=\mu'(u_j)$ for $2\leq j\leq c$ in our construction.
Therefore, by \Cref{lem:contractincoext} and the previous observation about $\ca P_0$, 
the matroid $\overline{\mu'}(t)$ is the direct sum of the matroids $\mu'(u_1),\ldots,\mu'(u_c)$.
Considering this over all $t=s_i$ where $i\in\{1,\ldots,b-1\}$, we have verified condition b) of \Cref{def:mixedcd}.
\end{proof}

\begin{lemma}\label{lem:N+decomposition}
Consider the setup of \Cref{lem:N+expansion} for matroids $N$ and~$N^+$ and sets $D_1,Y$ where $N=N^+\setminus Y\contract D_1$, 
for the starting mixed cd-decomposition $(T,\mu,\nu,\tau)$ of $N$,
the constructed mixed cd-decomposition $(T,\mu',\nu,\tau)$ of $N^+$, and a leaf $t_0$ of~$T$.
Then the matroid $M'=\mu'(t_0)\contract\,Y\setminus D_1$ is a direct sum of the matroids $M_0\contract B$ and~$M_0\contract A$, 
where $M_0=\mu(t_0)$ in~$T$ and $(A,B)$ is the chosen bipartition of~$E(M_0)$.

Moreover, if $(T,\mu,\nu,\tau)$ is of depth~$d$ and $\cpdpd(M_0)=\lambda_{M_0}(A)+\max\{\cpdpd(M_0\contract B),$ $\cpdpd(M_0\contract A)\}$, 
then there is a mixed cd-decomposition $(T_1,\mu_1,\nu_1,\tau_1)$ of the matroid $N^+$, also of depth~$d$, 
such that $T$ is a subtree of~$T_1$.
Furthermore, $T_1$ has more leaves than $T$ and the two new leaves of $T_1$ hold the matroids $M_0\contract B$ and~$M_0\contract A$.
\end{lemma}

\begin{proof}
Let, as above, $D_2\subseteq E(N)$ be the delete set and $C\subseteq E(N)$ be the contract set of $t_0$ in the decomposition~$(T,\mu,\nu,\tau)$.
Let $N'=N^+\setminus Y$ be as in \Cref{lem:N+expansion}.
By \Cref{lem:rfcontracting} applied to $N'$ and $N'\contract C$ and the bipartition $(A\cup D_1,\,E(N)-A)$ of $E(N')$,
we get that $N^+\contract C$ is a filled extension of $N'\contract C$ by $Y$ in $(A\cup D_1,\,E(N\contract C)-A)$.

Let $Z=E(N\contract C)-E(M_0)\supseteq D_2$ and $N_1=N^+\contract C\setminus Y=N'\contract C$ and $N_1^+=N^+\contract C$.
Note that $\mu'(t_0)=N^+\contract C\setminus Z$, and so 
\begin{align*}
M' &=\mu'(t_0)\contract\,Y\setminus D_1=(N^+\contract C)\setminus(Z\cup D_1)\contract\,Y =N_1^+\setminus(D_1\cup Z)\contract Y
.\end{align*}
Now, we apply \Cref{lem:rfdirectsum} to the matroids $N_1$ and $N_1^+$ and the partition of $E(N_1)$ into the four sets $(A,B,D_1,Z)$.
This is sound since $Z-D_2$ is a collection of components in $N_1\setminus D_2$ by \Cref{lem:N+expansion},
and $D_1\cup D_2$ is formed by series pairs by our construction.
We get that the matroid $N_1^+\setminus(D_1\cup Z)\contract Y=M'$
equals the direct sum of the matroids $M_0\contract A$~and~$M_0\contract B$ -- this is since $N_1\setminus Z\contract D_1=M_0$.

\medskip
For the second part, we construct the tree $T_1$ from $T$ by adding to $t_0$ a path of length $m=|Y|+|D_1|$ on vertices in order
$(t_0,t_1,\ldots,t_{m-1},t_m)$ and an additional leaf edge $\{t_{m-1},t'_m\}$.
We define $\mu_1$, $\nu_1$ and $\tau_1$ same as $\mu'$, $\nu$ and $\tau$, respectively, on all nodes of $V(T-t_0)$.
For $0\leq i<|Y|$, we set $\nu_1(t_i)=\mbox{`$\,\contract\,$'}$ and $\tau_1(t_i)=y\in Y$ ranging over all elements of~$Y$.
For $|Y|\leq i<m$, we set $\nu_1(t_i)=\mbox{`$\setminus$'}$ and $\tau_1(t_i)=e\in D_1$ ranging over all elements of~$D_1$.
Setting $\mu_1(t_0)=\mu'(t_0)$, we define $\mu_1(t_i)$ for $0<i<m$ accordingly -- to satisfy \Cref{def:mixedcd}\,b).
Then $\overline{\mu_1}(t_{m-1})=\mu'(t_0)\contract\,Y\setminus D_1=M'$.
Hence, at the end we can set $\mu_1(t_m)=M_0\contract A$ and $\mu_1(t'_m)=M_0\contract B$.

Let the function $f$ be as in \Cref{def:mixedcd}, and $\ell=\lambda_{M_0}(A)\geq1$.
Since $(T,\mu,\nu,\tau)$ is of depth at most~$d$, the number of vertices on the path from $t_0$
to the root of $T$ is $m_0=|C|+|D_2|+1\leq f(d-d_0)$ where $d_0=\cpdpd(\mu(t_0))$, by \Cref{def:mixedcd}\,c).
Furthermore, 
\begin{align*}
m &=|Y|+|D_1|=\lambda_{N'}(A\cup D_1)+|D_1|\leq\lambda_{N'\contract C}(A\cup D_1)+|C|+|D_1|
\\	&\leq  \ell+|D_1|+|C|+|D_1|=\ell+|C|+2|D_2|\leq\ell+2m_0
,\end{align*}
and so the number of vertices on the path from $t_m$ (as well as from~$t'_m$) to the root of $T_1$ is $m+m_0\leq\ell+3m_0$.
By the assumptions, $\cpdpd(\mu_1(t_m)),\,\cpdpd(\mu_1(t'_m)) \leq\cpdpd(M')=\cpdpd(M_0)-\ell=d_0-\ell$.
For that we estimate
\begin{align*}
f(d-d_0+\ell)=\tfrac32\cdot3^{d-d_0}\cdot3^{\ell}-\tfrac12 \geq\tfrac92\cdot3^{d-d_0}+\ell-\tfrac32=\ell+3f(d-d_0)
.\end{align*}
Hence, the number of vertices on the path from $t_m$ or $t'_m$ to the root of $T_1$ is at most 
$\ell+3m_0\leq\ell+3f(d-d_0)\leq f(d-(d_0-\ell))$, as required by \Cref{def:mixedcd}\,c).
\end{proof}

We are ready to finish a proof of \Cref{thm:maintech0}, which in turn confirms the main results of this paper.

\begin{proof}[Proof of \Cref{thm:maintech0}]
Let $d=\cpdpd(M)$. 
Note that by \Cref{obs:maxoncomps}, we may without loss of generality assume that $M$ is connected.

As in Step~\eqref{it:starti} of the proof outline in \Cref{sec:mixed},
we consider an arbitrary connected matroid $N$ such that $M$ is a minor of~$N$, and a mixed cd-decomposition $(T,\mu,\nu,\tau)$ of~$N$ which is of depth~$d$, 
for every node $t\in V(T)$ the matroid $\mu(t)$ is connected, and for every leaf $t\in V(T)$ it is $\emptyset\not=E(\mu(t))\subseteq E(M)$.
Such a decomposition exists by \Cref{obs:mixedbasic}\,a) and (possibly) \Cref{obs:mixedcomponents}.
Over all such possible choices of $N$ and $(T,\mu,\nu,\tau)$ we pick one which maximizes the number of leaves of~$T$.
(Observe that the condition $E(\mu(t))\subseteq E(M)$ at the leaves~$t$ ensures this maximum is at most~$|E(M)|$, since the matroids at the leaves are pairwise disjoint.)

First (Steps \eqref{it:startii} and \eqref{it:breaki}), we assume the possibility that for some leaf $t_0\in V(T)$, 
the connected matroid $M_0=\mu(t_0)$ has more than one element and $d_0=\cpdpd(M_0)>1$.

By \Cref{def:cpdpd}, there exists a pair of matroids $(M_1,M_2)$ which is a c$^+$d$^+$-transformation of~$M_0$ of thickness~$0<\ell<d_0$.
Up to duality (\Cref{obs:mixedduality}), we may assume that $(M_1,M_2)$ is a c$^+$-transformation of~$M_0$;
we may later dualise back the new constructed matroid and the decomposition without changing its parameters.
Hence, there exists a bipartition $(A,B)$ of $E(M_0)$ such that $\ell=\lambda_{M_0}(A)$, and $M_1=M_0\contract B$ and $M_2=M_0\contract A$.

As for Step~\eqref{it:corestep} of the outline,
we invoke \Cref{lem:N+expansion} on the matroid $N$, leaf $t_0$ and $(A,B)$ of~$M_0$.
This way we obtain a matroid $N^+$ (with a minor~$N$) and a mixed cd-decomposition $(T,\mu',\nu,\tau)$ of~$N^+$ with the same decomposition tree~$T$.
Note that $N^+$ is connected if $N$ is such.
Subsequently, we invoke companion \Cref{lem:N+decomposition} to obtain 
a new mixed cd-decomposition $(T_1,\mu_1,\nu_1,\tau_1)$ of the matroid $N^+$, which is of depth at most~$d$.
Possibly applying \Cref{obs:mixedcomponents} again, we may as well assume that for every node $t\in V(T_1)$ the matroid $\mu_1(t)$ is connected.
Since $T_1$ has more leaves than $T$, we have a contradiction to our maximal choice of~$T$.

Second (back in Step \eqref{it:startii}), we hence get that $|E(\mu(t_0))|=1$ for every leaf $t_0\in V(T)$.
By \Cref{obs:mixedbasic}\,b) we get that~$\mcdd(M)\leq\cdd(N)\leq f(d-1)=\tfrac32\cdot3^{d-1}-\tfrac12=\tfrac12(3^d-1)$, as claimed by \Cref{thm:maintech0}.
\end{proof}

\section{Conclusions}\label{sec:conclu}

We have proved that the branch-depth of every matroid is functionally equivalent to the minor closure of its cd-depth,
with up to an exponential gap.
We stress that the result holds for all (abstract) matroids, which makes the result substantially stronger than the
previous results of Bria\'nski, Kr{\'{a}}l', and Pek{\'{a}}rkov{\'{a}}~\cite{DBLP:journals/corr/abs-2402-16215old}
and Bria\'nski, Hlin\v{e}n\'y, Kr{\'{a}}l', and Pek{\'{a}}rkov{\'{a}}~\cite{DBLP:journals/corr/abs-2402-16215prep}
which prove a functional equivalence between branch-depth and the minor closure of cd-depth only for matroids
representable over an arbitrary field, that is, only for vector matroids.
The generalization to all matroids required the development of new techniques as those from 
\cite{DBLP:journals/corr/abs-2402-16215old,DBLP:journals/corr/abs-2402-16215prep} cannot work without a vector representation.

We mention that Bria\'nski, Hlin\v{e}n\'y, Kr{\'{a}}l', and Pek{\'{a}}rkov{\'{a}}~\cite{DBLP:journals/corr/abs-2402-16215prep}
actually prove a quadratic functional equivalence between branch-depth and the minor closure of cd-depth for representable matroids,
and this quadratic gap (coming from \Cref{thm:bdboundstar}) is provably asymptotically optimal in their case.
In our case of general matroids, we suspect that an exponential gap between the two measures is unavoidable.

\bibliography{bibliography}

\begin{thebibliography}{1}

\bibitem{DBLP:journals/corr/abs-2604-04896}
Jakub Balab{\'{a}}n, Petr Hlin\v{e}n{\'{y}}, Jan Jedelsk{\'{y}}, and
  Krist{\'{y}}na Pek{\'{a}}rkov{\'{a}}.
\newblock Measuring depth of matroids.
\newblock {\em CoRR}, abs/2604.04896, 2026.
\newblock \href {http://arxiv.org/abs/2604.04896} {\path{arXiv:2604.04896}}.

\bibitem{DBLP:journals/corr/abs-2402-16215prep}
Marcin Bria\'nski, Petr Hlin\v{e}n{\'{y}}, Daniel Kr{\'{a}}l', and
  Krist{\'{y}}na Pek{\'{a}}rkov{\'{a}}.
\newblock Branch-depth is minor closure of contraction-deletion-depth.
\newblock {\em In preparation}, 2026.

\bibitem{DBLP:journals/corr/abs-2402-16215old}
Marcin Bria\'nski, Daniel Kr{\'{a}}l', and Krist{\'{y}}na
  Pek{\'{a}}rkov{\'{a}}.
\newblock Branch-depth is minor closure of contraction-deletion-depth.
\newblock {\em CoRR}, abs/2402.16215.
\newblock \href {http://arxiv.org/abs/2402.16215} {\path{arXiv:2402.16215}}.

\bibitem{DeVKO20}
Matt DeVos, O{-}joung Kwon, and Sang{-}il Oum.
\newblock Branch-depth: Generalizing tree-depth of graphs.
\newblock {\em Eur. J. Comb.}, 90:103186, 2020.
\newblock \href {https://doi.org/10.1016/J.EJC.2020.103186}
  {\path{doi:10.1016/J.EJC.2020.103186}}.

\bibitem{DING199521}
G.~Ding, B.~Oporowski, and J.~Oxley.
\newblock On infinite antichains of matroids.
\newblock {\em Journal of Combinatorial Theory, Series B}, 63(1):21--40, 1995.
\newblock \href {https://doi.org/10.1006/jctb.1995.1003}
  {\path{doi:10.1006/jctb.1995.1003}}.

\bibitem{DBLP:journals/siamdm/GeelenGW06}
Jim Geelen, Bert Gerards, and Geoff Whittle.
\newblock Matroid {T}-connectivity.
\newblock {\em {SIAM} J. Discret. Math.}, 20(3):588--596, 2006.
\newblock \href {https://doi.org/10.1137/050634190}
  {\path{doi:10.1137/050634190}}.

\bibitem{Oxley}
James Oxley.
\newblock {\em Matroid theory}.
\newblock Oxford University Press, 2011.
\newblock \href {https://doi.org/10.5555/1197093} {\path{doi:10.5555/1197093}}.

\end{thebibliography}

\end{document}